\documentclass[lettersize,11pt]{article}
\usepackage{setspace}
\usepackage{lipsum}
\usepackage{amsfonts}
\usepackage{graphicx}
\usepackage{epstopdf}
\usepackage{amsmath} % assumes amsmath package installed
\allowdisplaybreaks[4]
\usepackage{amsfonts,mathrsfs}
\usepackage{amssymb}
\usepackage{color}
\usepackage{graphicx}
\usepackage{epsfig}
\usepackage{enumerate}
\usepackage{algorithm}
\usepackage{empheq}
\usepackage{bm}
\usepackage{accents}
\usepackage{cite}
\usepackage{hyperref}
\usepackage{balance}
\usepackage{marginnote}
\usepackage{setspace}
\usepackage{titlesec}
\usepackage{cancel}

\usepackage{algpseudocode}

\usepackage{geometry}

\usepackage{nomencl}

\usepackage{etoolbox}

\usepackage{orcidlink}

\usepackage{subcaption}
\ifpdf
\DeclareGraphicsExtensions{.eps,.pdf,.png,.jpg}
\else
\DeclareGraphicsExtensions{.eps}
\fi
\newtheorem{definition}{Definition}%{\itshape}{\bfseries}
\newtheorem{lemma}{Lemma}%{\it}{}
\newtheorem{theorem}{Theorem}%{\it}{}
\newtheorem{remark}{Remark}%{\it}{}
\newtheorem{assumption}{Assumption}%{\it}{}
\newtheorem{proof}{Proof}
\newcommand{\mc}{\mathcal}
\newcommand{\bb}{\mathbb}

\DeclareMathAlphabet{\mathbbmsl}{U}{bbm}{m}{sl}

\newcommand{\col}{\operatorname{col}}

\newcommand{\0}{\mathbf{0}}
\newcommand{\1}{\mathbf{1}}

\newcommand{\Rmnum}[1]{\expandafter\@slowromancap\romannumeral #1@}
\newcommand{\eod}{\ensuremath{\hfill\Box}}
\newcommand{\qedd}{\ensuremath{\hfill \blacksquare}}

\newcommand{\hosseinsay}[1]{{\color{blue}[Hossein: #1]}}

\makenomenclature

\patchcmd{\thenomenclature}{\item[\@tempboxa]}{\item[]\hangindent\nomlabelwidth \hangafter1 \makebox[\nomlabelwidth][l]{\@tempboxa}}{}{}

\renewcommand{\nomgroup}[1]{%
  \ifthenelse{\equal{#1}{A}}{\item[\textit{Operators}]}{%
  \ifthenelse{\equal{#1}{B}}{\vspace{3mm} \item[\textit{Sets \& Indexes}]}{%
  \ifthenelse{\equal{#1}{C}}{\vspace{3mm}\item[\textit{Parameters}]}{%
  \ifthenelse{\equal{#1}{D}}{\vspace{3mm}\item[\textit{Functions \& Variables}]}{}}}}%
}

\begin{document}

\title{Explicit Flexibility Provision by Energy Communities: Envelope Quantification, Optimal Offering, and Activation}

\author{Wicak Ananduta, 
Hossein Fani, Tom Cuypers,
and Anibal Sanjab
        % <-this % stops a space
%\thanks{}% <-this % stops a space
\thanks{The authors are with the Flemish Institute for Technological Research (VITO) and EnergyVille (email addresses: \texttt{\{wicak.ananduta, hossein.fani, tom.cuypers, anibal.sanjab\}@vito.be}). This work is supported by the Horizon Europe U2Demo project (grant agreement No. 101160684).}}

\markboth{ieee transactions on smart grid}%
{Shell \MakeLowercase{\textit{et al.}}: A Sample Article Using IEEEtran.cls for IEEE Journals}


\maketitle

\begin{abstract}
This paper proposes an integrated framework for flexibility envelope quantification, optimal offering, and activation by energy communities (ECs) with flexible assets. First, the maximum upward and downward flexibility is quantified as envelope limits with respect to the optimal energy-sharing baseline, considering the operational constraints of flexible assets. Second, flexibility bid prices are derived based on the marginal energy cost of providing flexibility. The corresponding optimal bid quantities are determined using a bilevel optimization problem, which is proven to be equivalent to a tractable convex single-level formulation. Furthermore, an optimal disaggregation mechanism is developed to activate flexibility requests among community members. Theoretical results establish the feasibility and the profitability of the derived flexibility activations. Numerical simulations of an EC comprising households equipped with photovoltaic systems, batteries, and heat pumps corroborate the theoretical results and provide additional sensitivity analyses of the flexibility envelope, optimal quantity, and flexibility price.
%The results demonstrate that extending the flexibility period increases the optimal bid quantities until saturation, and the proposed disaggregation mechanism successfully fulfills flexibility requests while maintaining a positive net benefit for the EC.
%The results further demonstrate that partial and full activation requests can be accommodated while maintaining a positive community net benefit.
\end{abstract}

%\begin{keywords}
%Key words: Prosumers, energy communities, flexibility provision, optimal bid, optimization
%\end{keywords}

\nomenclature[A]{$\col(\cdot)$}{Column-stacking}
\nomenclature[A]{$\otimes$}{Kronecker product}
\nomenclature[A]{$(\cdot)^\top$}{Matrix/vector transpose}
\nomenclature[A]{$[\cdot]_+$}{Projection onto the nonnegative orthant, $[x]_+ := \max(x, 0)$ applied elementwise}
\nomenclature[A]{$[\cdot]_-$}{Projection onto the nonpositive orthant, $[x]_- := \min(x, 0)$ applied elementwise}
\nomenclature[A]{$\operatorname{abs}(\cdot)$}{Absolute value}

\nomenclature[B]{$n$}{prosumer index}
\nomenclature[B]{$t$}{discrete time index}
\nomenclature[B]{$[a,b]$}{Continuous set of points $\{x \in \bb R \mid a \leq x \leq b\}$ for $a,b \in \bb R$ }
\nomenclature[B]{$\mc T$}{Set of discrete-time indices}
\nomenclature[B]{$\mc T^{\mathrm{a}}$}{Set of flexibility activation time indices}
\nomenclature[B]{$\mc T^{\mathrm{f}}$}{Set of flexibility time indices}
\nomenclature[B]{$\bb R$ ($\bb R_{\geq 0}$)}{Set of (non-negative) real numbers}
\nomenclature[B]{$\mc P$}{Set of prosumers}
\nomenclature[B]{$\mc U$}{Constraint set of decision variables}

\nomenclature[C]{$e$}{Inflexible energy profile of prosumer}
\nomenclature[C]{$\lambda^{\mathrm b}$}{price of buying energy}
\nomenclature[C]{$\lambda^{\mathrm s}$}{price of selling energy}
\nomenclature[C]{$\lambda^{\mathrm f}$}{remuneration price of activating flexibility}
\nomenclature[C]{$(\cdot)^\circ$}{Baseline value}
\nomenclature[C]{$\Delta_{\mathrm c}^{\mathrm r}$}{Flexibility request quantity}
\nomenclature[C]{$T_s$}{Sampling time}
\nomenclature[C]{$\lambda^{\mathrm{m,u}}$ ($\lambda^{\mathrm{m,d}}$)}{Price bound of upward (downward) flexibility}
\nomenclature[D]{$p$}{Net energy profile}
\nomenclature[D]{$u$}{Collection of decision variables of flexible assets}
\nomenclature[D]{$J^{\mathrm e}$}{Energy cost function}
\nomenclature[D]{$J^{\mathrm f}$}{Flexibility payoff function}
\nomenclature[D]{$\Delta_{\mathrm c}^{\mathrm d}$ ($\Delta_{\mathrm c}^{\mathrm u}$)}{Maximum technical downward (upward) flexibility of the community }
\nomenclature[D]{$\Delta_{\mathrm c}$}{Deviation of net energy profile}
\nomenclature[D]{$\pi^{\mathrm d}$ ($\pi^{\mathrm u}$)}{Price offer for downward (upward) flexibility}

% \printnomenclature

\section{Introduction}

Power distribution networks are undergoing a transition toward increased electrification, decarbonization, and digitalization. This transition is achieved by the growing integration of distributed energy resources (DERs) and electrified flexible technologies, such as batteries, electric vehicles, and heat pumps. Energy communities (ECs) have emerged as one of the key organizational models supporting this transition by enabling consumers, local authorities, and other small actors to collectively participate in energy generation, sharing, and aggregation \cite{EU2018RED,EU2019EMD}. By coordinating local and collective resources, ECs can improve the utilization of renewable energy, reduce energy costs for their members, and promote more active participation of consumers in energy system management.
% Beyond energy sharing, ECs can also provide flexibility to the power system by adjusting their offtake from or injection into the grid in response to system or market needs.

Energy sharing and the coordination of local resources within ECs are typically achieved through an energy management mechanism \cite{Barabino2023EnergyCommunities}. The main objective of such mechanisms is often to minimize the collective energy cost of community members while coordinating distributed generation, storage, and flexible demand \cite{Putratama2023}. 
% Existing studies have proposed both centralized and decentralized energy management frameworks \cite{Gasca2025FairnessEC}. In centralized approaches, a community manager or central controller determines the optimal schedules of the community resources, usually by solving a system-level optimization problem. In contrast, decentralized approaches distribute the decision-making process among prosumers, thereby reducing the computational burden and preserving a higher degree of user autonomy. 
For example, a centralized and hierarchical energy management framework was proposed in \cite{Tian7265065} to coordinate the community resources and optimize economic operation. Decentralized approaches commonly rely on peer-to-peer energy trading, bilateral negotiation, and local decision-making among prosumers, as proposed in \cite{Sanjab2024GridImpact,Ahmadi2025UserCentricEMS,Paudel8490840}.
Beyond energy sharing, ECs can also provide flexibility to the power system by adjusting their offtake from, or injection into, the grid in response to system or market needs.
% However, these studies mainly focus on energy sharing or peer-to-peer energy trading, while explicit flexibility provision from ECs remains less explored.

ECs can provide flexibility to support power system operation by mitigating congestion through shifting net demand in time and volume, reducing peak demand, and managing renewable energy generation \cite{Ponnaganti2023FlexibilityReview}. This flexibility can be provided either implicitly through price-responsive mechanisms, such as time-of-use tariffs, or explicitly through offered flexibility volumes (capacity reservation and energy activations) to system operators via flexibility markets.
{Compared with individual users, ECs face additional challenges in quantifying and offering flexibility. These include coordinating individual and shared flexible assets, aggregating their flexibility into collective market commitments, and disaggregating activation requests among community members while ensuring technically feasible delivery and economically rational operation.}
% Quantifying and offering flexibility from ECs is challenging, as the available flexibility depends on their net consumption baseline, the technical constraints of DERs, and the economic incentives associated with flexibility provision. 
% Evidence from energy-sharing pilots also shows that high local self-consumption does not necessarily lead to grid-beneficial demand response when participants lack real-time information and controllable flexible assets \cite{Viadere2025Promoting}. 
{Therefore, an EC must have the capabalities to} \textit{quantify the flexibility available around a baseline schedule, determine whether a flexibility offer is economically attractive, and implement the requested activation.}

% The quantified flexibility of ECs can be offered to flexibility markets to support system operators, particularly in congestion management, voltage support, and balancing services \hosseinrevise{\cite{kessels2026}}. European examples include Fluvius's flexibility procurement through NODES in Belgium, UK Power Networks' use of Piclo in the United Kingdom, GOPACS for coordinated congestion management in the Netherlands, and the FIRMe demonstration through Piclo Flex in Portugal.

% \hosseinrevise{Local flexibility markets (LFMs) enable ECs to provide flexibility in the form of grid-support services, such as congestion management and voltage support, with European examples including NODES in Belgium, Piclo in the UK and Portugal, and GOPACS in the Netherlands \cite{kessels2026}.}
% These initiatives highlight opportunities for ECs to generate additional revenue by providing flexibility while helping with network operations. As remuneration in several flexibility markets depends on the offered quantity and price, determining the optimal flexibility bids while ensuring technical feasibility is essential to maximize economic benefits for ECs.

Several studies have investigated the technical capability of ECs to provide flexibility services. Early works showed that ECs can coordinate controllable loads, local renewable generation, and shared storage to deliver flexibility services such as peak shaving and ramp-rate reduction \cite{Garella2019Provision}. A two-stage scheduling model is presented in \cite{Cruz2023Provision}, in which the EC, equipped with local photovoltaic (PV) generation, a battery, and flexible loads, provides upward and downward reserves to the DSO. Studies from large-scale European projects, such as the SUSTENANCE and SERENE projects \cite{BakJensen2025Flexibility}, further confirm that technical EC flexibility can be obtained from different resources, including electric-vehicle (EV) charging, heat pumps (HPs), thermal storage, and PV-battery systems. These works determine the technical potential of EC flexibility, but they mainly focus on operational scheduling rather than on explicit bid construction and community benefits.

A number of other studies have focused on the quantification of flexibility and market clearing. In \cite{Nagpal2022Local}, the authors proposed a hierarchical energy management framework in which flexibility envelopes are used to quantify upward and downward load flexibility, while EC energy storage is considered to provide capacity services. The authors in \cite{Talari2024Sequential} proposed a sequential local energy and flexibility market-clearing framework in which ECs determine available upward and downward flexibility and subsequently participate in a network-aware LFM. These works are important for estimating technically feasible flexibility. However, they do not fully address how an EC should determine its flexibility offer price and quantity, nor how the resulting market request should be dispatched among the members.

More recent works have connected EC operation with external market participation and revenue sharing. For example, in \cite{Mustika2023SelfConsumption}, the authors studied an EC that provides manual frequency restoration reserves (mFRR) using residential batteries while maintaining collective targets. In \cite{Costa2026Unlocking}, the authors assessed the value of EC flexibility across day-ahead, intraday, automatic frequency restoration reserve (aFRR), and LFMs, with a profit redistribution mechanism between an aggregator and the community participants. 
{A three-stage framework is proposed in \cite{Faraji2026HeterogeneousREC} for DSO-coordinated flexibility procurement, asset redispatch, and revenue allocation among EC members. However, flexibility requests and remuneration are determined through DSO market clearing, with an iterative coordination mechanism ensuring feasible delivery.}

These studies mainly focus on assessing (multi-)market value streams from an EC or aggregator perspective using simplified redistribution rules. Bidding strategies have also been studied for aggregators, demand response resources, EVs, and intermittent resources in energy and reserve markets \cite{Iria2019OptimalBidding,Hajebrahimi2020ScenarioWise,Lee2022DataDriven,Huang2025Strategic}. Nevertheless, these studies generally treat the EC or the aggregator as the market-facing decision maker and do not explicitly integrate EC-level optimal bids and associated flexibility disaggregation.
Therefore, existing studies either quantify available flexibility, dispatch flexible assets, or evaluate market revenues. 
% To close the gap, an integrated framework is required to address the explicit optimal flexibility-offering problem of an EC and the subsequent activation and disaggregation of a flexibility request.
{Addressing these gaps requires an integrated framework that quantifies the technically feasible flexibility of an EC considering individual and shared asset constraints, determines economically optimal flexibility offer prices and quantities, and disaggregates activation requests within EC while ensuring feasible delivery and economically beneficial operation.}

This paper develops a framework for explicit flexibility provision by ECs that jointly considers technical flexibility quantification, profitable flexibility offering,  and flexibility disaggregation.
The main contributions of this paper are summarized as follows:
\begin{itemize}
    \item We develop a method to quantify the flexibility envelope at the EC level with respect to the baseline energy-sharing schedule. The proposed quantification accounts for the operational constraints of flexible assets. We further establish a feasibility guarantee of the envelope (Theorem \ref{th:technical_flexibility}), showing that any flexibility activation within the computed flexibility range can be technically implemented by the community.
    \item We derive economically optimal flexibility offer prices and quantities for market participation. In particular, we characterize bid prices that guarantee profitability for the EC (Theorem \ref{th:minimum_price}). Subsequently, we formulate a bilevel optimization problem to compute the flexibility quantity to be offered. The formulation is tractable (Theorem \ref{th:equivalence}), and the optimal quantity is proven to maximize the profit from flexibility provision (Theorem \ref{th:willingness_to_activate}). 
    \item We propose an optimal flexibility activation mechanism that allocates community-level flexibility requests among community members by optimally rescheduling their flexible assets, thus ensuring the technical feasibility of delivering the committed collective flexibility. 
\end{itemize}
Additionally, we validate the proposed framework using a numerical case study, which allows us to capture the impact of several design dimensions. The simulations (i) analyze the impact of the flexibility period and activation period on available flexibility quantity and prices, (ii) illustrate the profitability of the computed flexibility offers, and (iii) evaluate community- and prosumer-level outcomes under flexibility activation.

The remainder of this paper is organized as follows. Section \ref{sec:flex_provision} introduces the energy-sharing model and the explicit flexibility provision setting for ECs. Section \ref{sec:max_flex_quant} presents the method for computing the flexibility envelope. Section \ref{sec:opt_flex} develops the calculation of the optimal flexibility offer and activation. Section \ref{sec:result} includes the numerical case study, and Section \ref{sec:conclusion} concludes the paper. The proofs of all technical results are provided in the appendix.

\subsection*{Notation}
The set of (non-negative) real numbers is denoted by $\bb R$ ($\bb R_{\geq 0}$). The operator $\col(\cdot)$ stacks its arguments in one column. 
%The set of discrete-time indices is denoted by $\mc T:=\{t_1, t_2,\dots, t_T\}$ and its cardinality is denoted by $T$. 
The Kronecker product is denoted by $\otimes$. The projection onto the non-negative orthant and that onto the non-positive orthant are denoted by $[\cdot]_+:=\max(\cdot,0)$ and $[\cdot]_-:=\min[\cdot,0]$, respectively. The operator $\operatorname{abs}(\cdot)$ provides the absolute value of its argument. If the arguments are a vector, then the operations are done element-wise. The vector of all ones (zeros) is denoted by $\1 (\0)$. The cardinality of a set is denoted by $|\cdot|$. The Cartesian product of an indexed family of sets is denoted by $\prod_{i=1}^N \mc A_i:=A_1 \times \dots \times A_N $. %The factorial operator is denoted by $\cdot!$.

\section{Energy sharing model and flexibility provision} \label{sec:flex_provision}
%\subsection*{Prosumers}
\subsection{Energy sharing model}

Let the set of $N$ prosumers in the energy community be denoted by $\mc P =\{p_1, p_2, \dots, p_N\}$. Each prosumer $n \in \mc P$, has a net energy profile, denoted by $\bm e_n :=\col((e_{n,t})_{t\in\mc T}) \in \bb R^{T}$, which aggregates the energy consumption and non-dispatchable generation, such as PV. The set $\mc T:=\{t_1, t_2,\dots, t_T\}$ denotes the set of discrete-time indices, e.g., $T=24$ for a daily schedule of energy sharing with a sampling time of $1$ hour. As a convention, $e_{n,t} > 0$ implies that prosumer $n$ consumes energy while $e_{n,t} < 0$ implies that it generates energy. These prosumers can own flexible/dispatchable devices, such as HPs, batteries, and EVs, for which the prosumers must determine their operating points (schedules). We denote the collection of operating point decisions of each prosumer $n \in \mc P$ at time $t$ by $u_{n,t} \in \bb R^{U_n}$, where $U_n \geq 1$ and we concatenate the decisions over the entire time horizon by  $\bm u_n:=\col((u_t)_{t\in\mc T})$. We note that, $u_{n,t}$ consists of the operating point decisions and possibly other auxiliary decision variables\footnote{For instance, to model a battery, the state-of-charge of the battery can be considered as an auxiliary decision variable.} needed to model the flexible assets owned by prosumer $n$. We consider Assumption \ref{as:flexible_individual_asset_constraint} on the model of the individual and collective assets.
\begin{assumption}
	\label{as:flexible_individual_asset_constraint}
	For each prosumer $n\in\mc P$, $\bm u_n$ is constrained by a compact and convex set $\mc U_n \subset \bb R^{U_n T}$, i.e., it holds that 
	\begin{equation}
		\bm u_n \in \mc U_n, \quad \forall n \in \mc P.
		\label{eq:flexible_individual_asset_constraint}
	\end{equation}
\end{assumption}
\begin{remark}
	Assumption \ref{as:flexible_individual_asset_constraint} is not restrictive, as common models of batteries, HPs, and other flexible devices considered in the literature of energy sharing satisfy this assumption. For instance, see \cite{Paudel8490840,han2019incentivizing,Iria2019OptimalBidding,Barabino2023EnergyCommunities, cordova2023aggregate}. \eod 
\end{remark}

%\subsection*{Net energy of the community}
We consider a distribution network representation level under which the entire EC is connected (e.g., on the lower voltage side of an MV/LV or HV/MV transformer, or at a defined feeder level, among others). Thus, based on the energy profiles and flexible assets available within the community, the net energy offtake/injection of the community, denoted by $\bm p_{\mathrm c}:=\col((p_{\mathrm c, t})_{t \in \mc T}) \in \bb R^T$, is defined by:

\begin{equation}
	\label{eq:power_balance_community}
	\begin{aligned}	
		\bm p_{\mathrm c} &= \sum_{n \in \mc P} \bm p_n, \\
		\bm p_n &= \left(\bm e_n + (I_T \otimes \1_{U_n}^\top) \bm u_n  \right), 
	\end{aligned}
\end{equation}
where $\bm p_n \in \bb R^T$ denote the power balance of prosumer $n \in \mc P$.

%\subsection*{Cost function of the community}
The energy cost of the community is denoted by $J(\bm p_{\mathrm c}):\bb R^{T} \to \bb R$ and defined by the function: 
\begin{align}
	\label{eq:cost_function}
	J^{\mathrm e}(\bm p_c):= 
		((\bm \lambda^{\mathrm b})^\top[\bm p_c]_+ + (\bm \lambda^{\mathrm s})^\top[\bm p_c]_-)T_s,
\end{align}
where $\bm \lambda^{\mathrm b}=\col((\lambda_t^{\mathrm b})_{t\in\mc T})$ and $\bm \lambda^{\mathrm s}=\col((\lambda_t^{\mathrm s})_{t\in\mc T})$, respectively, collect the (dynamic) buying and selling energy prices, $\lambda_t^{\mathrm b}, \lambda_t^{\mathrm s} \in \bb R_{\geq 0}$, for all $t\in \mc T$, and $T_s$ denotes the sampling time.  An assumption  on these prices that is commonly considered in the literature and typically holds in actual electricity markets %, %particularly in countries with high penetration of renewable sources \hosseinsay{See Anibal's comment}, 
is given by Assumption \ref{as:energy_prices} \cite{han2019incentivizing,feng2020coalitional,lee2014direct}.

\begin{assumption}
	\label{as:energy_prices}
	{The buying price is never lower than the selling price, i.e., $  \lambda_t^{\mathrm b} \geq \lambda_t^{\mathrm s},$ for all $ t 
    \in 
    \mc T$.} \eod
\end{assumption}
 \begin{remark}
The time-varying nature of the electricity prices considered in this paper generalizes the fixed prices in \cite{chakraborty2019analysis, han2019incentivizing}, which also considers Assumption \ref{as:energy_prices}. For instance, the real contract with suppliers reported in \cite{Ovaere2024_DemandResponse} specifies a higher electricity buying price than the selling price when both prices are non-negative. This observation supports the practicality of Assumption \ref{as:energy_prices}. 
\eod 
 \end{remark}
 
The optimal schedules of all flexible assets over the entire time horizon in $\mc T$ can be computed by solving a joint optimization problem:
\begin{equation}
	\begin{aligned}
		\min_{\bm u_n, \forall n \in \mc P} \ & J^{\mathrm e}(\bm p_{\mathrm c}) \\
		\mathrm{s.t.} \ & \text{\eqref{eq:flexible_individual_asset_constraint}--\eqref{eq:power_balance_community}},
	\end{aligned}
	\label{eq:centralized_control_model}
\end{equation}
where $J(\bm p_{\mathrm c})$ is as defined in \eqref{eq:cost_function}. We note that in \eqref{eq:power_balance_community}, $\bm e_n$, for all $n \in \mc P$, are problem parameters. Note that by Assumption \ref{as:flexible_individual_asset_constraint}, Problem \eqref{eq:centralized_control_model} is always feasible.

\begin{remark}
	The electricity prices  in the objective function \eqref{eq:cost_function} can include (time-varying) grid tariffs. Furthermore, the local constraint set $\mc U_n$ can include an operating envelope or grid limit for each prosumer. Thus, our formulation covers a rather general setting where other types of flexibility mechanisms are operational. \eod 
\end{remark}
\iffalse 
\begin{remark}
	As opposed to the centralized energy management scheme, a decentralized scheme requires each prosumer individually optimizes its schedule and subsequently sends the fixed schedules of the individually owned flexible assets together with their energy profiles to the community manager. Given this information, the community manager can then optimize the schedules of the collectively invested assets. 
\end{remark}
\fi

\subsection{Explicit flexibility provision}
We consider an explicit flexibility mechanism where the EC $\mc P$ is a part of the flexibility portfolio of a flexibility service provider (FSP). Therefore, this EC must be able to inform the FSP of the maximum amount of aggregated flexibility that they can provide, as well as the price of activating its flexibility, where this flexibility is computed with respect to a defined baseline (i.e., a counterfactual energy profile estimation that would have
occurred had a flexibility service not been activated \cite{lind2024baseline}). Subsequently, if there is a request from the FSP to activate flexibility, they must be able to adjust the schedule of their members, i.e., the deviated schedule from the baseline to deliver the committed flexibility dynamic volume (i.e., the flexibility profile). 
In this work, the baseline is obtained from the optimal schedule, as formally defined as follows:
\begin{definition}[Baseline]
	\label{def:baseline}
	Let $({\bm p}_c^{\circ}, ({\bm u}_n^{\circ})_{n \in \mc P})$ be an optimal solution to Problem \eqref{eq:centralized_control_model}. The net energy profile ${\bm p}_c^{\circ}$ is considered as the baseline profile of the energy community. \eod 
\end{definition}

%Since ${\bm p}_c^{\circ}$ yields the least energy cost for the community, Definition \ref{def:baseline} implies that the community is being truthful in reporting their baseline.  %This self nomination baselining approach is currently considered in around $30\%$ of the surveyed European LFMs in \cite{kessels2026}. Furthermore, since no uncertainties are considered, the baseline in Definition \ref{def:baseline} is the best estimate as compared to other baselining methodologies, such as statistical baselining methods (e.g., XofY methods \cite{wang2021modeling}) \hosseinsay{See Anibal's comments}.

We next introduce how an EC can quantify its technically available flexibility. We consider a setting in which an SO requests flexibility during a defined flexibility activation period, denoted by $\mc T^{\mathrm a} \subseteq \mc T$. In this respect, we also consider that the EC can only deviate their baseline operation during a defined flexibility period, denoted by $\mc T^{\mathrm f} \subseteq \mc T$. This flexibility period is intended to also allow for flexibility preparation and rebound effects, i.e., deviating from the baseline schedule to be able to deliver flexibility during the flexibility activation period. As such, we consider that $\mc T^{\mathrm a} \subseteq \mc T^{\mathrm f}$. Furthermore, it is then implied that during the time period $\mc T \setminus \mc T^{\mathrm f}$, the community must operate according to their baseline, i.e., their net offtake/injection are equal to $p_{c,t}^\circ$, for all $t \in \mc T \setminus \mc T^{\mathrm f}$.

\section{Flexibility envelope quantification}
\label{sec:max_flex_quant}

We next introduced our proposed methodology for quantifying the maximum aggregated upward and downward flexibility, denoted respectively by $\bar \Delta_{\mathrm c,t}^{\mathrm u}$ and  $\bar \Delta_{\mathrm c,t}^{\mathrm d}$, that the EC can provide for a period $\mc T^{\mathrm a}$. By our convention, upward flexibility  is non-positive (i.e., $\Delta_{\mathrm c,t}^{\mathrm u} \leq 0$), implying that the EC lowers its offtake or increases its injection. Conversely, downward flexibility is non-negative ($\Delta_{\mathrm c,t}^{\mathrm d} \geq 0$), implying that the EC increases its offtake or lowers its injection. We compute the maximum upward and downward flexibility potential by solving dedicated optimization problems whose objective is to maximize community-level flexibility, i.e., the aggregated adjustment of the power schedules from the community-level baseline, $\bm p_c^\circ$, particularly during the flexibility activation period, $\mathcal{T}^a$, while abiding by all asset constraints. By denoting the adjustment of net injection/offtake of the community by $\Delta_{c,t}$, for all $ t\in \mc T^{\mathrm a}$, the balancing equations that must be satisfied by the energy community are as follows:

\begin{subequations}
	\begin{align}
		\Delta_{\mathrm c,t} + p_{c,t}^\circ &= \sum_{n \in \mc P}  \left(1^\top u_{n,t} + e_{n,t}\right), \quad \forall t \in \mc T^{\mathrm a}, \label{eq:balancing_in_flexible_period} \\
		p_{c,t}^\circ  &=  \sum_{n \in \mc P} \left(1^\top u_{n,t} + e_{n,t}\right), \quad \forall t \in \mc T \backslash \mc T^{\mathrm{f}},
		\label{eq:balancing_notin_flexible_period}
	\end{align}
	\label{eq:balancing_flex_quantification}%
\end{subequations}
where \eqref{eq:balancing_in_flexible_period} captures the balancing equations during the activation period $\mc T^\mathrm a$. As such, the aggregated injection/offtake of the EC can be modified by $\Delta_{\mathrm c,t} \in \bb R$ from its baseline, i.e., $p_{c,t}^\circ = \sum_{n \in \mc P} \left(e_{n,t} + u_{n,t}^\circ  \right)$, and this is accommodated by adapting the schedule $u_{n,t}$ on the right-hand side of  \eqref{eq:balancing_in_flexible_period}.   %During the period $\mathcal{T}^\mathrm{f} \setminus \mc T^{\mathrm a}$, no constraints are imposed by the community manager on the users’ decision variables and only constraint \eqref{eq:flexible_individual_asset_constraint} restricts the adaptation of $u_{n,t}$. This period allows rebound effects, e.g., for shiftable loads to provide flexibility in $\mathcal{T}^\mathrm{a}$ while still satisfying their desired demand within the $\mathcal{T}^\mathrm{f}$. 
Meanwhile, \eqref{eq:balancing_notin_flexible_period} reflects the inflexibility period where the net offtake/injection of the EC must be equal to its baseline.

As such, by considering the balancing equations in \eqref{eq:balancing_in_flexible_period}--\eqref{eq:balancing_notin_flexible_period}, we  formulate the following optimization problem to compute {the maximum flexibility available at the community level:}
\vspace{10pt}
\begin{subequations}
	\begin{align}
		(	\bm u^\star, (\Delta_{\mathrm c,t}^{\mathrm s})_{t \in \mc T^{\mathrm a}}) \in & \notag \\ \arg\min_{\bm u, (\Delta_{\mathrm c,t})_{t \in \mc T^{\mathrm a}}} \ & f^{\mathrm s} \label{eq:objective_max} \\
		\mathrm{s.t.} \ & \text{\eqref{eq:flexible_individual_asset_constraint}, \eqref{eq:power_balance_community}, \eqref{eq:balancing_flex_quantification} hold},\notag \\
		% & J^\mathrm c(p_\mathrm c) \leq J^\mathrm f(\Delta_\mathrm{c,t}),  \label{eq:non_negative_profit_upward}\\
        & \Delta_{\mathrm c,t} \in \mc C^{\mathrm s}, \quad \forall t \in \mc T^{\mathrm a}, \label{eq:domain_flex}\\
        & b_{\mathrm c}(\Delta_{\mathrm c,t} - \Delta_{\mathrm c,t'}) = 0, \quad \forall t, t' \in \mc T^{\mathrm a}, \label{eq:constant_volume}
	\end{align}
\label{eq:max_flexibility}%
\end{subequations}
{for both upward and downward direction, i.e., $\mathrm s \in \{\mathrm u, \mathrm d\}$. The objective function \eqref{eq:objective_max} is defined by:}
\begin{equation}
    f^{\mathrm s} = \begin{cases}
        \sum_{t \in \mc T^{\mathrm a}}  \Delta_{\mathrm c,t}, \quad \mathrm{s} = \mathrm u, \\
        \sum_{t \in \mc T^{\mathrm a}}  -\Delta_{\mathrm c,t}, \quad \mathrm{s} = \mathrm d,
    \end{cases}
\label{eq:objective_max_flex_definition}
\end{equation}
{which aims at maximizing the available flexibility volume in either direction during the flexibility activation request period $\mathcal T^{\mathrm a}$. The set  $\mc C^s$ in \eqref{eq:domain_flex} defines the domain of the flexibility, i.e., $\mc C^{\mathrm s}= \bb R_{\leq 0}$ for $\mathrm s = \mathrm u$ and $\mc C^{\mathrm s}= \bb R_{\geq 0}$ for $\mathrm s = \mathrm d$.} 
Furthermore, by considering \eqref{eq:power_balance_community} and \eqref{eq:balancing_flex_quantification} as balancing constraints, all flexible assets can deviate from their baseline (and optimal) schedules computed by solving Problem \eqref{eq:centralized_control_model} to maximize the volume of flexibility provided while  respecting the assets' constraints imposed in \eqref{eq:flexible_individual_asset_constraint}. {Finally, the constraint \eqref{eq:constant_volume} enforces a constant flexibility volume for the entire activation period $\mc T^{\mathrm a}$ if $b_{\mathrm c} \in \{0,1\}$, which is a binary problem parameter, is set to $1$.}

%Our first result verifies the computed flexibility envelope, i.e., the community can provide upward flexibility at most $\Delta_{\mathrm c,t}^{\mathrm u}$ or downward flexibility at most $\Delta_{\mathrm c,t}^{\mathrm d}$.
{Problem \eqref{eq:max_flexibility} provides the upper limits of available flexibility in both upward and downward directions. We next prove that any point within the computed range is also feasible. }
\begin{theorem}[Feasibility]
	\label{th:technical_flexibility}
	Let Assumption \ref{as:flexible_individual_asset_constraint} hold. Let the upward and downward flexibility, $\Delta_{\mathrm c,t}^{\mathrm u}$ and $\Delta_{\mathrm c,t}^{\mathrm d}$, respectively, be computed by solving Problem \eqref{eq:max_flexibility}, resulting in the following flexibility envelope:
    \begin{equation}
    \mc D_t := \begin{cases}
        [\Delta_{c,t}^{\mathrm u}, \quad 0], & \text{for upward flexibility,} \\
        [0, \quad \, \Delta_{c,t}^{\mathrm d}], & \text{for downward flexibility,}
    \end{cases}
\label{eq:constraint_set_flexibility_request}
\end{equation}
	for all $t \in \mc T^{\mathrm a}$. Then, there exist feasible asset schedules $\bm u_n \in \mc U_n$, for all $n \in \mc P$, to adjust the net offtake/injection of the community $p_{c,t} = p_{c,t}^\circ + \Delta_{c,t}$, for any $\Delta_{c,t} \in \mc D_t$ and all $t \in \mc T^{\mathrm a}$.\eod 
\end{theorem}
Theorem \ref{th:technical_flexibility} essentially shows that $\bm{\mc D} := \prod_{t \in \mc T^{\mathrm a}}\mc D_t$ is the flexibility envelope of the energy community, in which they can feasibly adjust their net offtake/injection.
\iffalse 
\begin{remark}
	Activating both upward and downward in one activation period $\mc T^{\mathrm a}$ might not be possible, as there might not exist feasible schedules for the assets that satisfy the assets' constraints.  \eod
\end{remark}\fi 
\iffalse 
\begin{remark}
    Additional constraints to Problems \eqref{eq:max_upward_flexibility} and \eqref{eq:max_downward_flexibility} can be added to enforce a constant flexibility provision. This modification does not change the problem structure and, thus, Theorem \ref{th:technical_flexibility} still holds.
\end{remark}

\begin{remark}
We can remove the constant-volume constraints in \eqref{eq:constant_volume_upward} and \eqref{eq:constant_volume_downward}
from Problems \eqref{eq:max_upward_flexibility} and \eqref{eq:max_downward_flexibility}, respectively. By construction, i.e., the relaxation of the corresponding feasible sets, the total flexibility volumes under this time-varying flexibility quantity setting can be higher than those calculated from the original problems in \eqref{eq:max_upward_flexibility} and \eqref{eq:max_downward_flexibility}. \eod
\end{remark}
\fi 

\section{Optimal flexibility offer and activation} \label{sec:opt_flex}

After deriving the EC's technically feasible flexibility envelopes, we next compute the optimal flexibility offer, i.e., the flexibility volume and its corresponding price, for participation in a flexibility market. We suppose that such a mechanism has a linear remuneration function:
\begin{equation}
	J^{\mathrm f}((\Delta_{c,t})_{t \in \mc T^{\mathrm a}}):= \sum_{t \in \mc T^{\mathrm a}} -\lambda_t^{\mathrm f} \Delta_{c,t} T_s,
	\label{eq:remuneration_function}
\end{equation}
where $\lambda_t^{\mathrm f} \in \bb R$ denotes the remuneration price at $t$ and $\Delta_{c,t}$ denotes the flexibility volume provided by the energy community at time step $t$. We note that positive $J^{\mathrm f}$ is a payoff for the community and can be achieved when $\lambda_t^{\mathrm f}$ is positive for upward flexibility provision and $\lambda_t^{\mathrm f}$ is negative for downward flexibility provision, as is commonly considered.

In a flexibility market, the remuneration price is determined by the bid prices submitted to the market. When the market uses the \emph{pay-as-bid} rule, a market participant whose bid is cleared is remunerated according to its bid price. Conversely, when the market uses the \emph{pay-as-cleared} rule, the remuneration is based on the cleared market prices, which depend on the bid prices submitted. Therefore, in both instances, it is important for the market participant to determine a bid price that maximizes the benefit from providing flexibility. It can be shown that the calculated bid price at least covers the marginal energy cost of flexibility activation. Notably, we derive a suitable bid price by evaluating the marginal energy cost associated with activating the maximum available flexibility, as demonstrated next.

\subsection{Flexibility bid price calculation}
\label{sec:bid_price_calculation}
For the subsequent analysis, we suppose that the energy community has some flexibility volume, i.e., the flexibility envelope, $\bm{
\mc D}$ is non-empty, as stated in Assumption \ref{as:non_zero_max_flex}.
\begin{assumption}
    \label{as:non_zero_max_flex}
    The maximum upward and downward flexibility volume is non-zero, i.e.,
    \begin{equation*}
        \sum_{t \in \mc T^{\mathrm a}} \Delta_{c,t}^{\mathrm u} < 0, \quad \text{or} \quad
        \sum_{t \in \mc T^{\mathrm a}}  \Delta_{c,t}^{\mathrm d} > 0.
    \end{equation*}
    \eod 
\end{assumption}

We denote by $J^{\mathrm{e,u}}$ the optimal energy cost of rescheduling the energy community to fully activate the maximum upward flexibility, $ \Delta_{c,t}^{\mathrm u}$, for all $t \in \mc T^{\mathrm a}$. This cost can be computed by solving the following rescheduling problem:
\begin{subequations}
	\begin{align}
	\min_{\bm u_n, \forall n \in \mc P} \ & J^{\mathrm e}(\bm p_{\mathrm c}) \\
		\mathrm{s.t.} \ & \text{\eqref{eq:flexible_individual_asset_constraint}, \eqref{eq:power_balance_community}, and \eqref{eq:balancing_flex_quantification} hold}, \notag  \\
		& \Delta_{c,t} = \Delta_{c,t}^{\mathrm r}, \forall t \in \mc T^{\mathrm a},	\label{eq:flex_request}	
	\end{align}
	\label{eq:reschedule}%
\end{subequations}
where $\Delta_{c,t}^{\mathrm r}$ denotes the flexibility request. Indeed, $J^{\mathrm{e,u}}$ is the optimal value of Problem \eqref{eq:reschedule} when $\Delta_{c,t}^{\mathrm r} = \Delta_{c,t}^{\mathrm u}$, for all $t \in \mc T^{\mathrm a}$. Similarly, the optimal energy cost to fully activate the maximum downward flexibility, $J^{\mathrm{e,d}}$, is the optimal value of Problem \eqref{eq:reschedule} where $\Delta_{c,t}^{\mathrm r} = \Delta_{c,t}^{\mathrm d}$, for all $t \in \mc T^{\mathrm a}$. We now define the following marginal flexibility prices for upward and downward flexibility:
\begin{align}
	\lambda^{\mathrm{m,u}} &= \frac{J^{\mathrm{e,u}} - J^{\mathrm{e}}({\bm p}_c^{\circ})}{\sum_{t \in \mc T^{\mathrm a}} |\Delta_{c,t}^{\mathrm u}| T_s }, \label{eq:price_upward}\\
	\lambda^{\mathrm{m,d}} &= -\frac{J^{\mathrm{e,d}} - J^{\mathrm{e}}({\bm p}_c^{\circ})}{\sum_{t \in \mc T^{\mathrm a}} \Delta_{c,t}^{\mathrm d}  T_s }, \label{eq:price_downward}
\end{align}
which are the per-unit additional costs (from the baseline costs) of activating the maximum technically feasible flexibility volume, as derived in Problem \eqref{eq:max_flexibility}.

We next show, in Theorem \ref{th:minimum_price}, the profitability of pricing flexibility according to \eqref{eq:price_upward}--\eqref{eq:price_downward}.  
\begin{definition}[Bounds of flexibility remuneration prices]
\label{def:bid_price_bounds}
    The flexibility remuneration price $\lambda_t^{\mathrm f}$, for all $t \in \mc T^{\mathrm a}$ satisfies:
    $$ \begin{cases}
    \lambda_t^{\mathrm f} \geq \lambda^{\mathrm{m,u}}, \ \ \text{for upward flexibility provision}, \\
    \lambda_t^{\mathrm f} \leq \lambda^{\mathrm{m,d}}, \ \ \text{for downward flexibility provision},\ \ 
\end{cases}$$
for all $t \in \mc T^{\mathrm a}$, where $\lambda^{\mathrm{m,u}}$ is defined in \eqref{eq:price_upward} and $\lambda^{\mathrm{m,d}}$ is defined in \eqref{eq:price_downward}. \eod 
\end{definition}

\begin{theorem}[Profitability]
	\label{th:minimum_price}
	Let Assumptions \ref{as:flexible_individual_asset_constraint}, \ref{as:energy_prices}, and \ref{as:non_zero_max_flex} hold. If the remuneration prices $\lambda_t^{\mathrm f}$ satisfies the bounds in Definition \ref{def:bid_price_bounds}, then the activation of flexibility request $\Delta_{c,t}^{\mathrm r}$, for any $\Delta_{c,t}^{\mathrm r} \in \mc D_t$, for all $t \in \mc T^{\mathrm a}$, where 
    the flexibilty envelope $\mc D_t$ is defined in \eqref{eq:constraint_set_flexibility_request},
    does not incur losses, i.e., 
	\begin{equation}
		J^{\mathrm f}((\Delta_{c,t}^{\mathrm r})_{t \in \mc T^{\mathrm a}}) \geq J^{\mathrm{e}}(\tilde{\bm p}_c) - J^{\mathrm{e}}({\bm p}_c^{\circ}),
		\label{eq:profitability_inequality}
	\end{equation}
	where $\tilde{\bm p}_c$ is an optimal net offtake/injection schedule obtained by solving Problem \eqref{eq:reschedule}. 
	 \eod
\end{theorem}

%Note that a similar result as in Theorem \ref{th:minimum_price} also holds for the downward flexibility provision, i.e., providing downward flexibility within the range $[0, \Delta_{c,t}^{\mathrm d}]$, for all $t \in \mc T^{\mathrm a}$, is profitable if $\lambda_t^{\mathrm f} < \pi^{\mathrm d}$. 

%\wicaksay{computing optimal quantity offer goes here}
{
Theorem \ref{th:minimum_price} demonstrates that the bounds on the remuneration price for flexibility provision (see Definition \ref{def:bid_price_bounds}) ensure a non-negative profit from this activity. Therefore, when participating in a flexibility market, an EC can set its bid price within these bounds, ensuring that if its flexibility offer is accepted, it is not only technically feasible to deliver (as captured in Theorem \ref{th:technical_flexibility}), but is also economically rational (Theorem \ref{th:minimum_price}).}

%Theorem \ref{th:minimum_price} shows that the bounds on the remuneration price of flexibility provision (see Definition \ref{def:bid_price_bounds}) ensure that this activity has non-negative profit. Therefore, when an EC participates in a flexibility market, it should set their bid price following these bounds.

\subsection{Optimal flexibility bid quantity}
\label{sec:optimal_bid_quantity}
Since the flexibility prices derived from \eqref{eq:price_upward} and \eqref{eq:price_downward} are computed based on Problem \eqref{eq:reschedule}, in which the maximum flexibility is enforced, the resulting remuneration for providing flexibility only covers the marginal cost of its activation. Consequently, when the maximum technical flexibility is activated, \eqref{eq:profitability_inequality} holds with equality, i.e., the EC achieves a net zero profit. However, based on Theorem \eqref{th:technical_flexibility}, any deviation from the baseline within the flexibility envelope, i.e., $\Delta_{c,t}^{\mathrm r} \in \mc D_t$, is feasible for Problem \eqref{eq:reschedule}. 
%Thus, we can then pose the question of what would be the optimal bid quantity that maximizes the community profit given a certain remuneration price $\lambda^{\mathrm f}$. This question can formulated as a bi-level optimization problem, for each flexibility direction, as follows:

{
This, then, raises the question of determining the optimal bid quantity, within the feasible flexibility envelopes, that maximizes the community's profit for a given flexibility remuneration price, $\lambda^f$, which would then feed into the derivation of the optimal price, quantity flexibility offer that the EC can submit. For each flexibility direction, this can be formulated as a bilevel optimization problem, as follows:}
\begin{subequations}\label{eq:bilevel_problem}
\begin{align}
\max_{\bm \Delta_{c}^{\mathrm r}} \quad 
    & J^{\mathrm f}((\Delta_{c,t}^{\mathrm r})_{t \in \mc T^{\mathrm a}}) - (\hat J^{\mathrm e}((\Delta_{c,t}^{\mathrm r})_{t \in \mc T^{\mathrm a}}) - J^{\mathrm e}(\bm p_c^\circ) )
    \label{eq:bilevel_upper}\\
\text{s.t.} \quad 
    & \Delta_{c,t}^{\mathrm r} \in \mc D_t, \quad \forall t \in \mc T^{\mathrm a}, \label{eq:flexibility_request_constraint}\\
    & \hat J^{\mathrm e}((\Delta_{c,t}^{\mathrm r})_{t \in \mc T^{\mathrm a}}) =
    \begin{cases}
        \min_{\bm u_n, \forall n \in \mc P, \bm \Delta_{c}} \; J^{\mathrm e}(p_c) 
    \label{eq:bilevel_lower}\\
       \text{s.t.} \quad \text{\eqref{eq:flexible_individual_asset_constraint}, \eqref{eq:power_balance_community}, and \eqref{eq:balancing_flex_quantification} hold}, \\
    \qquad  \Delta_{c, t} = \Delta_{c,t}^{\mathrm r}, \quad \forall t \in \mc T^{\mathrm a},
    \end{cases}
\end{align}
\label{eq:bi-level_optimal_quantity_calculation}%
\end{subequations}
where the objective of the upper-level problem in \eqref{eq:bilevel_upper} is to maximize the profit, i.e., the difference between flexibility remuneration (revenue) and the cost of flexibility provision. The flexibility remuneration function $J^{\mathrm f}$ is defined in \eqref{eq:remuneration_function}. Furthermore, $\hat J^{\mathrm e}$ denotes the optimal cost value of the rescheduling problem \eqref{eq:reschedule} for a certain value of flexibility request $\Delta_{c,t}^{\mathrm r}$,  as stated in   \eqref{eq:bilevel_lower}, which is the lower-level optimization, while $J^{\mathrm e}(\bm p_c^\circ)$, which is a scalar, is the baseline cost. Additionally, the flexibility request $\Delta_{c,t}^{\mathrm r}$ is constrained in \eqref{eq:flexibility_request_constraint} by the line segment $\mc D_t$, which is defined in \eqref{eq:constraint_set_flexibility_request}.

While a convex bi-level problem is in general NP hard \cite{camacho2024metaheuristics}, we can notably solve Problem \eqref{eq:bi-level_optimal_quantity_calculation} in polynomial time by defining an equivalent convex single-level representation, as formally stated next.

\begin{theorem}[Tractability]
\label{th:equivalence}
Let Assumptions \ref{as:flexible_individual_asset_constraint}, \ref{as:energy_prices}, and \ref{as:non_zero_max_flex} hold.    The solution set to Problem \eqref{eq:bi-level_optimal_quantity_calculation} coincides with the solution set to the following convex single-level problem:
    \begin{equation}\label{eq:single_level_optimal_quantity_calculation}
    \begin{aligned}
        \max_{\bm u_n, \forall n \in \mc P, \bm \Delta_{c}} \quad 
        & J^{\mathrm f}((\Delta_{c,t})_{t \in \mc T^{\mathrm a}})) - (J^{\mathrm e}(p_c) - J^{\mathrm e}(\bm p_c^\circ) )
        \\
        \text{s.t.} \         &\text{\eqref{eq:flexible_individual_asset_constraint}, \eqref{eq:power_balance_community}, and \eqref{eq:balancing_flex_quantification} hold},  \\ 
        & \Delta_{c, t} \in \mc D_t, \quad \forall t \in \mc T^\mathrm a,
    \end{aligned}
\end{equation}
where the remuneration function $J^{\mathrm f}$ is defined as in Problem \eqref{eq:bi-level_optimal_quantity_calculation}, and $\mc D_t$ is defined in \eqref{eq:constraint_set_flexibility_request}. \eod
\end{theorem}
\iffalse 
\begin{IEEEproof}
    \hosseinsay{The proof is provided in Appendix~\ref{app:equivalence}.}
\end{IEEEproof}
\fi

\subsection{Flexibility bid computation}
\label{sec:algorithm}

Sections \ref{sec:bid_price_calculation}--\ref{sec:optimal_bid_quantity} show that computing an optimal (quantity-price) bid pair is computationally tractable. The procedure is summarized in Algorithm \ref{algo:bid}. Using this algorithm, the optimal upward and downward flexibility bid sets $(\mathcal{B}^{\mathrm u}, \mathcal{B}^{\mathrm d})$ are determined. It is worth noting that, although both upward and downward flexibility offers for a given activation period are calculated and submitted, the community can respond to only one of them, depending on the system request. 
% while in Step 2, the optimal downward flexibility bid set $\mathcal{B}^{\mathrm d}$ is obtained. Finally, the optimal offer $(\mathcal{B}^{\mathrm u}, \mathcal{B}^{\mathrm d})$ is submitted to the market for the community. 
{Typically, the EC will receive a remuneration price equal or higher than their bid price when their bid is accepted, as formally stated in Assumption \ref{as:pricing_scheme_market}. As noted in \cite{kessels2026}, the {pay-as-bid} pricing scheme is the most common among existing local flexibility markets. Meanwhile, under a uniform {pay-as-clear} scheme and a convex market formulation, the remuneration price can be higher than the bid price. %Therefore, we consider Assumption \ref{as:pricing_scheme_market}.
} 
%Subsequently, depending on the pricing mechanism applied by the market, the energy community will receive a remuneration price equal or higher than their bid price when their bid is accepted as described in   Remark \ref{as:pricing_scheme_market}, which consider the most common pricing schemes in existing local flexibilty markets \cite{kessels2026}.

\begin{assumption}
\label{as:pricing_scheme_market}
    It holds that  $\lambda^{\mathrm f} \geq \pi^{\mathrm u}$, for upward flexibility provision, and $\lambda^{\mathrm f} \leq \pi^{\mathrm d}$, for downward flexibility provision. \eod 
\end{assumption}

% \begin{algorithm}[htbp]
% \caption{Two-step flexibility offer calculation}
% \label{algo:bid}
% \begin{algorithmic}
% \wicaksay{to be updated}
% \State \textbf{1): Upward flexibility bid}
% \State \hspace{1em} Compute $\Delta_{\mathrm c,t}^{\mathrm u}$ as a solution to \eqref{eq:max_upward_flexibility},
% \State \hspace{1em} Calculate $J^{\mathrm{e,u}}$ as a optimal value of \eqref{eq:reschedule},
% \State \hspace{1em} Calculate bid price $\pi^\mathrm u$ using \eqref{eq:price_upward},
% \State \hspace{1em} Calculate $(\Delta_{c,t}^{\mathrm u \star})_{t \in \mc T^{\mathrm a}}$ as a solution to \eqref{eq:single_level_optimal_quantity_calculation},
% \State and set $\mc B^\mathrm u :=\col((\pi^\mathrm u, \Delta_{c,t}^{\mathrm u \star})_{t \in \mc T^{\mathrm a}})$.

% \vspace{2mm}
% \State \textbf{2): Downward flexibility bid}
% \State \hspace{1em} Compute $\Delta_{\mathrm c,t}^{\mathrm d}$ as a solution to \eqref{eq:max_downward_flexibility},
% \State \hspace{1em} Calculate $J^{\mathrm{e,d}}$ as a optimal value of \eqref{eq:reschedule},
% \State \hspace{1em} Calculate bid price $\pi^\mathrm d$ using \eqref{eq:price_downward},
% \State \hspace{1em} Calculate $(\Delta_{c,t}^{\mathrm d \star})_{t \in \mc T^{\mathrm a}}$ as a solution to \eqref{eq:single_level_optimal_quantity_calculation},
% \State and set $\mc B^\mathrm d :=\col((\pi^\mathrm d, \Delta_{c,t}^{\mathrm d \star})_{t \in \mc T^{\mathrm a}})$.

% \vspace{2mm}
% \State \textbf{Output:} $(\mc B^\mathrm u, \mc B^\mathrm d)$ for flexibility period $\mc T^\mathrm a$

% \end{algorithmic}
% \end{algorithm}

\begin{algorithm}[!t]
\caption{\small{Flexibility bid calculation}}
\label{algo:bid}
\begin{algorithmic}[1]
\setlength{\itemsep}{1pt}
\For{$s \in \{\mathrm{u},\mathrm{d}\}$}
    \State Compute $\Delta_{c,t}^{s}$ by solving \eqref{eq:max_flexibility}.
    \If{$\sum_{t\in\mathcal T^{\mathrm a}}
        |\Delta_{c,t}^{s}| > 0$}
        \State Compute $J^{\mathrm{e},s}$ by solving
        \eqref{eq:reschedule} with
        $\Delta_{c,t}^{\mathrm r}=\Delta_{c,t}^{s}$.
        \State Set the bid price $\pi^s$ such that
        $$ \begin{aligned}
    \pi^s &\geq\lambda^{\mathrm{m,u}}, \quad \text{if } s = \mathrm u, \\
    \pi^s &\leq\lambda^{\mathrm{m,d}}, \quad \text{otherwise},\ \ 
\end{aligned}$$
\qquad \quad where $\lambda^{\mathrm{m,u}}$ and $\lambda^{\mathrm{m,d}}$ are defined in \eqref{eq:price_upward} and \eqref{eq:price_downward}.

        \State Compute $\Delta_{c,t}^{s\star}$ by solving \eqref{eq:single_level_optimal_quantity_calculation} with $\lambda^{\mathrm f} = \pi^s$.

        \State Set
        $\mathcal B^s \gets
        \col((\pi^s,\Delta_{c,t}^{s\star})
        _{t\in\mathcal T^{\mathrm a}})$.
    \Else
        \State $\mathcal B^s \gets \emptyset$.
    \EndIf
\EndFor
\State \textbf{Output:}
$(\mathcal B^{\mathrm u},\mathcal B^{\mathrm d})$
\end{algorithmic}
\end{algorithm}

Algorithm \ref{algo:bid} provides a methodological solution for how an EC can optimize the quantity and price of their flexibility for market participation. 
This observation is formally stated in Theorem \ref{th:willingness_to_activate}, which shows the effectiveness of Algorithm \ref{algo:bid}. 
\begin{theorem}[Activation rationality]
\label{th:willingness_to_activate}
Let Assumptions \ref{as:flexible_individual_asset_constraint}, \ref{as:energy_prices},   \ref{as:non_zero_max_flex}, and \ref{as:pricing_scheme_market}  hold. Consider either an upward or downward flexibility  bid, i.e., a price-quantity pair, calculated using Algorithm \ref{algo:bid}. If this bid is cleared, either fully or partially, the EC maximizes its profit by activating the cleared flexibility volume. \eod
\end{theorem}

\subsection{Activation of flexibility request}
\label{sec:flex_act}
When an EC must activate its flexibility according to the cleared (requested) flexibility volume, $\Delta^{\mathrm r}_{\mathrm c,t}$, for all $t \in \mc T^{\mathrm a}$, the flexibility request can be readily disaggregated and community members can collectively deliver the EC flexibility commitments by (re-)scheduling their assets through solving
\begin{equation}\label{eq:redispatch}
    \begin{aligned}
        \max_{\bm u_n, \forall n \in \mc P, \bm \Delta_{c}} \quad 
        & J^{\mathrm f}((\Delta_{c,t})_{t \in \mc T^{\mathrm a}})) - (J^{\mathrm e}(p_c) - J^{\mathrm e}(\bm p_c^\circ) )
        \\
        \text{s.t.} \         &\text{\eqref{eq:flexible_individual_asset_constraint}, \eqref{eq:power_balance_community}, and \eqref{eq:balancing_flex_quantification} hold},  \\ 
        & \Delta_{c, t} =\Delta^{\mathrm r}_{\mathrm c,t}, \quad \forall t \in \mc T^\mathrm a,
    \end{aligned}
\end{equation}
which is a slight modification of Problem \eqref{eq:single_level_optimal_quantity_calculation}, as $\mc D_t$ is not defined by \eqref{eq:constraint_set_flexibility_request} but rather as %:
%\begin{equation*}
 $   \mc D_t = \left\{ \Delta^{\mathrm r}_{\mathrm c,t} \right\}.$ 
   % \label{eq:flex_request_redispatch}
%\end{equation*}
Note that, by solving Problem \eqref{eq:redispatch}, the EC
considers a profit maximization objective, instead of only energy cost minimization as in \eqref{eq:centralized_control_model}. Furthermore, by Theorem \ref{th:technical_flexibility}, this rescheduling problem is always feasible.

\section{Numerical simulation}
\label{sec:result}

To demonstrate the applicability of the proposed flexibility quantification, bidding, and disaggregation mechanisms, a stylized EC comprising five households is considered as a case study. Each household (H) is assumed to be equipped with a PV system and a battery. Furthermore, H1, H3, and H5 are additionally equipped with HPs which 
% that are used to regulate the indoor temperature of the household, modeled as first-order dynamics with {parameters trained from real world Belgian data for different building envelopes [ref].} These HPs
can be used for flexibility provision while the heating systems of the other households are not flexible. 
{The flexible assets are modeled using common convex formulations from the literature, such as those presented in \cite{Paudel8490840,han2019incentivizing,Iria2019OptimalBidding,Barabino2023EnergyCommunities, cordova2023aggregate}.} 
The fixed load and PV generation profiles are derived from publicly available real-world data from the Flemish distribution system operator (DSO) \cite{FluviusData} and the Belgian transmission system operator (TSO) OpenData platform \cite{EliaPV2024}, respectively.
The characteristics of the households and their flexible appliances are summarized in Table~\ref{tab:EC-case}. It should be noted that the type and characteristics of the appliances affect the value of the available flexibility. However, they do not affect the performance of the proposed methods and algorithms. {The retail tariffs for both offtake and injection are calculated using Belgian electricity suppliers' pricing based on the 2024 day-ahead wholesale electricity spot prices \cite{Ovaere2024_DemandResponse}.}

The simulation is conducted for two representative days: a summer day with high solar irradiation, during which the community is likely to inject power into the grid, and a cold winter day, during which HPs increase the community’s electricity offtake from the grid. These two cases demonstrate the applicability of the proposed mechanisms for the explicit provision of both downward and upward flexibility, respectively.

\begin{table}[!tp]
\centering
\caption{\small{Characteristics of the EC's households and their flexible appliances}}
%\scriptsize
%\renewcommand{\arraystretch}{1.5}
%\resizebox{0.9\linewidth}{!}{
\begin{tabular}{p{21mm}ccccc}
\hline
\hline
\textbf{Parameter} & \textbf{H1} & \textbf{H2} & \textbf{H3} & \textbf{H4} & \textbf{H5} \\
\hline
\hline
Battery capacity / power (kWh/kW) & 16/10 & 15/9 & 15/5 & 16/9 & 15/9 \\
Heat pump power rating (kW)           & 10    & --   & 10   & --   & 11   \\
PV generation power rating (kW)           & 10    & 9    & 7    & 10   & 10   \\
\hline
\end{tabular}
%}
\label{tab:EC-case}
% \vspace{-4mm}
\end{table}

\subsection{Quantified flexibility envelopes}

To quantify the maximum upward and downward flexibility that the EC can technically provide, the activation period, $\mathcal{T}^{\mathrm{a}}$, and the flexibility period, $\mathcal{T}^{\mathrm{f}}$, are set to four and eight hours, respectively. For the summer day, the activation period is defined from 13:00 to 17:00, when the system may require downward flexibility due to excess PV generation. For the winter day, the activation period is defined from 18:00 to 22:00, when the system may require upward flexibility to accommodate the night consumption peak.
The sensitivity of the maximum available flexibility to the lengths of these periods is investigated later in this section.

\begin{figure}[!t]
    \centering
    \includegraphics[width= 0.8 \linewidth]{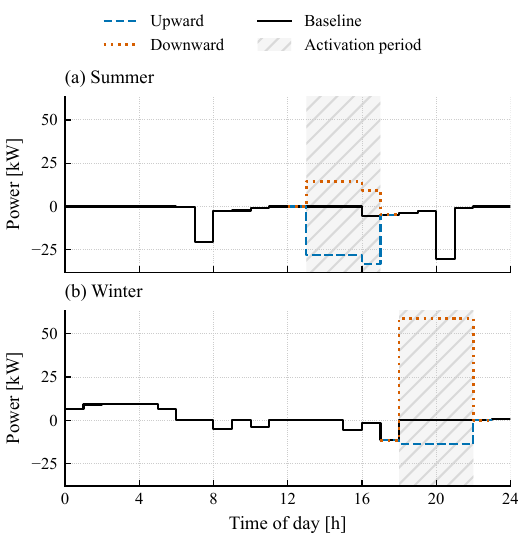}
    \caption{\small{Flexibility envelopes (maximum downward and upward) calculated for the (a) summer, and (b) winter days}}
    \label{fig:max-flex}
    \vspace{-4mm}
\end{figure}

The flexibility envelopes of the EC for the summer and winter days are illustrated in Fig.~\ref{fig:max-flex}. The envelope is calculated with respect to the baseline, which corresponds to the EC optimal energy schedule. The results show that the community offers greater upward flexibility in summer, reaching approximately 28 kW during the activation period. This observation is primarily associated with PV-driven battery charging in the baseline schedule, which reduces charging or switches to discharging, thereby decreasing net grid consumption relative to the baseline. Conversely, downward flexibility is more limited because ongoing battery charging in the baseline reduces the remaining charging headroom, while space heating by HPs is disabled in the summer.

In contrast, the community offers larger downward flexibility in winter, reaching approximately 58 kW. This result arises from the potential to increase HPs consumption and shift batteries from baseline discharging to charging, thereby increasing net grid consumption during the evening activation period when PV generation is almost zero. Note that these flexibility envelopes are quantified based on the technical constraints of the community assets and are required to be constant throughout the activation period ($b_{\mathrm c} = 1$ in Problem \eqref{eq:max_flexibility}). Therefore, the community can bid only up to these values, depending on the calculated bidding price, as further illustrated in the optimal flexibility bid calculation presented next.

\subsection{Optimal flexibility offer (price and quantity)}

The optimal flexibility offer that the EC can submit to flexibility markets consists of the optimal price and quantity for both upward and downward flexibility. 
The bounds of bid prices for upward and downward flexibility for the winter and summer days, are calculated using \eqref{eq:price_upward} and \eqref{eq:price_downward}, yielding $0.01142$~\texteuro/kWh and $-0.1260$~\texteuro/kWh, respectively. The corresponding optimal bid quantities are then determined by solving \eqref{eq:single_level_optimal_quantity_calculation}, as outlined in Algorithm~\ref{algo:bid}, resulting in 18.09 kWh and 34.50 kWh for upward and downward flexibility, respectively. These values are lower than the maximum technical volumes, which are 55.36 kWh and 58.44 kWh, respectively, illustrating that offering at the technical limits is not economically optimal.

\begin{figure}[!t]
    \centering
    
    \begin{subfigure}{0.24\textwidth}
        \centering
        \includegraphics[width=\linewidth]{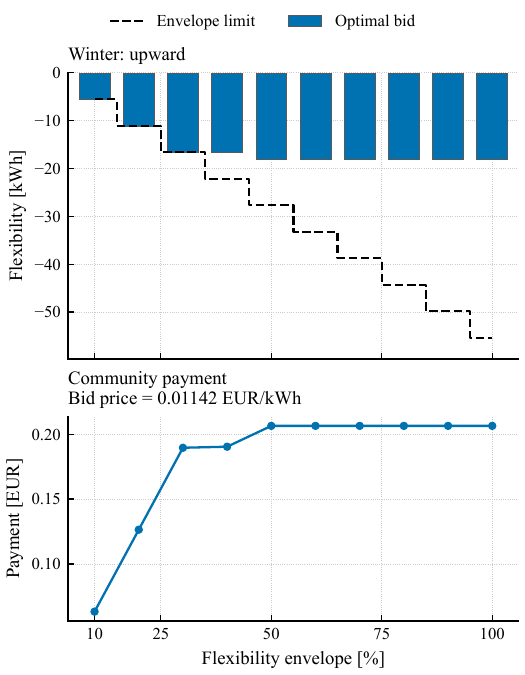}
        % \caption{Upward}
        \label{fig:sub1}
    \end{subfigure}
    % \hfill
    \begin{subfigure}{0.24\textwidth}
        \centering
        \includegraphics[width=\linewidth]{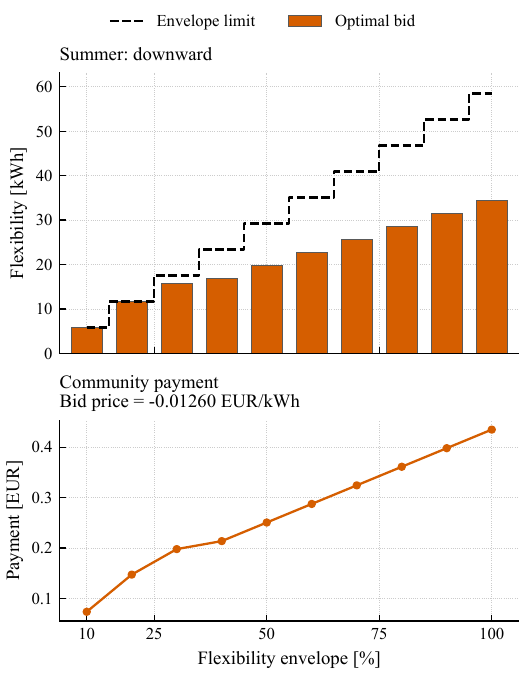}
        % \caption{Downward}
        \label{fig:sub2}
    \end{subfigure}
    \caption{\small{Optimal upward and downward flexibility bid quantities and community remuneration under varying envelope limits.}}
    \label{fig:opt-flex-quantity}
    \vspace{-4mm}
\end{figure}

%\wicaksay{discussion on sensitivity of optimal quantity w.r.t. envelope in Fig~\ref{fig:opt-flex-quantity}}
Furthermore, the computation of optimal bid quantities depends on the technical limits, i.e., the envelope $\mc D_t$ imposed in Problem  \eqref{eq:single_level_optimal_quantity_calculation}. Fig.~\ref{fig:opt-flex-quantity} shows how the optimal quantity changes under varying $\mc D_t$. Specifically,  the flexibility envelope $\mc D_t$ is discretized into ten levels, ranging from 10\% to 100\% of the quantified maximum volume in increments of 10\%. A monotonically increasing trend can be observed as the envelope is enlarged. Furthermore, as can be seen from the top left plot, the optimal upward flexibility quantities in the winter case are equal for the envelopes in the range of 50\% and 100\%, since an optimal value has been reached, and increasing the volume would not improve the profitability of the provision (shown in the bottom plots). In contrast, in the summer case (the right plots), the optimal downward quantity and, consequently, the maximum profit are only achieved when the envelope is at 100\%. 
Thus, this sensitivity analysis also illustrates how explicit flexibility provision can be limited, both in volume and profit. {This is of key practical relevance as such flexibility envelopes can be impacted by forms of flexible connection agreements, which are increasingly being adopted by system operators in Europe, for congestion management and connection requests queue coordination\cite{DeSanti2025FlexibleConnections}.}

% by the flexibility envelope, for instance due to a flexible connection agreement.

%The optimal bid prices and quantities are illustrated in Fig~\ref{fig:opt-flex-quantity}. 

%To evaluate the economic optimality of the calculated flexibility bids, the flexibility envelope $\mc D_t$ is discretized into ten levels, ranging from 10\% to 100\% in increments of 10\%. At each level, the available flexibility is limited to the corresponding fraction of the envelope, and \eqref{eq:single_level_optimal_quantity_calculation} is solved to determine the optimal flexibility quantity and the resulting community remuneration. Fig.~\ref{fig:opt-flex-quantity} compares the flexibility limits (dashed lines), the economically optimal quantities (bars), and the calculated bid quantities (dash-dotted lines). For upward flexibility, community remuneration increases until the optimal bid quantity is reached, beyond which additional technical flexibility within the envelope provides no further economic benefit. For downward flexibility, remuneration increases across the evaluated envelope levels, reaching its maximum at the full technical envelope limit. 

%The results, shown in Fig.~\ref{fig:opt-flex-quantity}, emphasize that in both upward and downward cases, the optimal bid quantity is lower than the maximum technically available flexibility, demonstrating that offering the entire flexibility potential does not necessarily maximize the EC's economic benefit. Therefore, the EC may not be sufficiently incentivized to provide its full technical flexibility potential. For instance, on a summer day, if the system operator requests 58~kWh of cumulative flexibility over the activation period, which corresponds to the flexibility envelope limit, it is economically beneficial for the EC to provide only 34.50 kWh. Hence, if the community submits an offer to the flexibility market, the optimal offered quantity would be 34.50 kWh, as this represents the economically preferred flexibility provision from the EC perspective. Similar results are observed for upward flexibility. 

\subsection{Sensitivity of flexibility offers to the flexibility period}

% The maximum technical flexibility values, for both downward and upward flexibility, and consequently the optimal flexibility offer prices are affected by the length of the flexibility period. The results illustrated in Fig.~\ref{fig:sensitivity-analysis} \wicaksay{also add the optimal bid quantity} show the technical flexibility quantity and the flexibility price for different  durations of flexibility-period while keeping the activation period constant, considering both upward and downward flexibility on summer and winter days. \wicaksay{we need to first explain what each row of this figure shows.} The results indicate that, as the flexibility period increases, the available technical flexibility increases but eventually saturates in all cases. A similar trend is observed for the flexibility prices: increasing the flexibility period reduces the price offered by the community up to a certain point, after which the price reaches a plateau. \wicaksay{for the price, it looks like it keeps decreasing, albeit the rate of decrease also decreases.} Therefore, from the community perspective, it is not necessary to deviate from the optimal energy-sharing schedule over the entire day to provide additional flexibility at lower prices during the activation period. 

\begin{figure}[!tp]
    \centering
    
    \begin{subfigure}{0.24\textwidth}
        \centering
        \includegraphics[width=\linewidth]{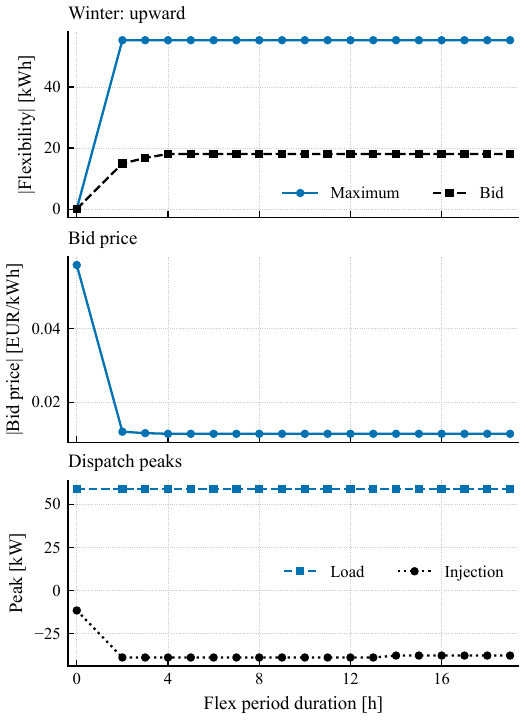}
        % \caption{Upward}
        \label{fig:sub1}
    \end{subfigure}
    % \hfill
    \begin{subfigure}{0.24\textwidth}
        \centering
        \includegraphics[width=\linewidth]{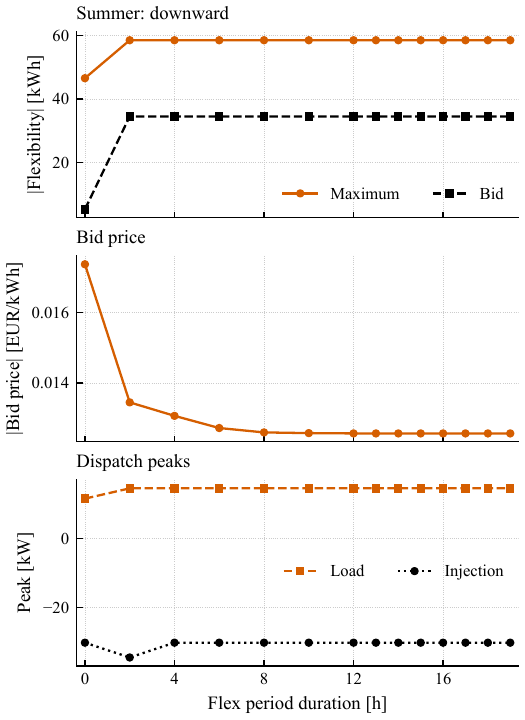}
        % \caption{Downward}
        \label{fig:sub2}
    \end{subfigure}
    
    \caption{\small{Impact of the flexibility period duration on flexibility envelope limits and flexibility offers (price and quantity), and peak grid exchange.}}
    \label{fig:sensitivity-analysis}
    \vspace{-4mm}
\end{figure}

The duration of the flexibility period, $\mc T^{\mathrm f}$, influences the flexibility envelope, optimal bid quantity, and bid price of the EC. Fig.~\ref{fig:sensitivity-analysis} presents the results of a sensitivity analysis for different flexibility period durations while keeping the activation period duration fixed at four hours, considering upward flexibility on a winter day and downward flexibility on a summer day. The first row compares the maximum technical flexibility with the optimal bid quantity. The second row in Fig.~\ref{fig:sensitivity-analysis} shows the corresponding bid price, and the third row illustrates the peak grid offtake and injection resulting from the EC dispatch after providing the flexibility.

As shown in Fig.~\ref{fig:sensitivity-analysis}, extending the flexibility period initially increases both the maximum technical flexibility and the optimal bid quantity, after which both reach saturation. %However, the optimal bid quantities remain below the corresponding technical limit, indicating that offering the entire available flexibility is not economically optimal for the EC. 
Regarding the bounds of the bid prices, the upward flexibility price remains nearly constant, whereas the downward flexibility price bound decreases as the flexibility period increases, with smaller reductions for longer periods. These results indicate that extending the rescheduling window beyond a certain duration provides limited additional economic benefits.

The flexibility period duration also influences the EC's peak grid offtake and injection, which are relevant to distribution and transmission system operations. As illustrated in the third row of Fig.~\ref{fig:sensitivity-analysis}, these peaks change primarily for shorter flexibility periods and show limited variation as the period is further extended. Although the observed trends depend on the EC's asset characteristics and operating conditions, the results suggest that a relatively short flexibility period can capture most of the flexibility and economic benefits without requiring asset rescheduling over an unnecessarily long period.

\subsection{Activation of the offered flexibility}

\begin{figure}[!tp]
    \centering
    
    \begin{subfigure}{0.24\textwidth}
        \centering
        \includegraphics[width=\linewidth]{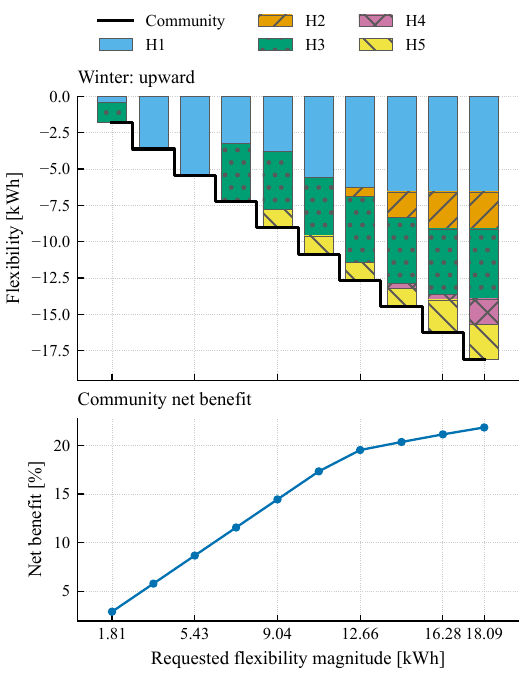}
        % \caption{Upward}
        \label{fig:sub1}
    \end{subfigure}
    % \hfill
    \begin{subfigure}{0.24\textwidth}
        \centering
        \includegraphics[width=\linewidth]{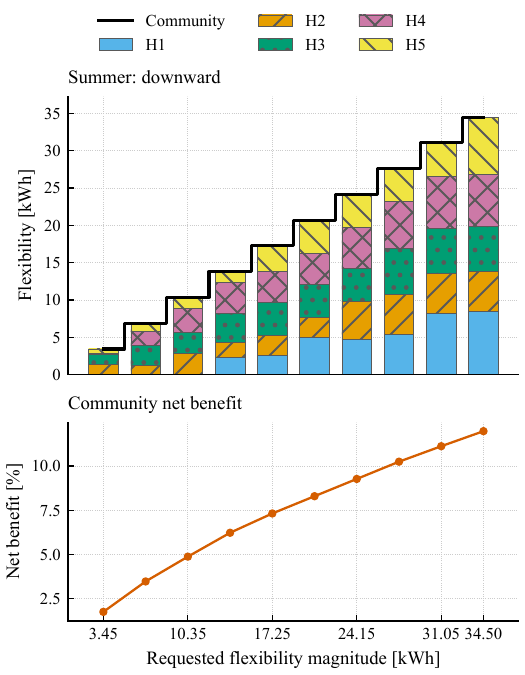}
        % \caption{Downward}
        \label{fig:sub2}
    \end{subfigure}
    \caption{\small{Flexibility disaggregation and community net benefit (normalized by the baseline energy cost) under different flexibility activation.}}
    \label{fig:disaggregation}
    \vspace{-4mm}
\end{figure}

To activate the accepted flexibility offer, the EC manager redispatches the community's flexible assets by solving \eqref{eq:redispatch}. Fig.~\ref{fig:disaggregation} illustrates the resulting household contributions and community net benefits for activation requests ranging from 10\% to 100\% of the optimal bid quantity, where 100\% corresponds to the full activation of the submitted bid. The upper panels show the disaggregation of the requested flexibility among households, while the lower panels present the corresponding community net benefit, defined as the flexibility remuneration minus the additional energy cost resulting from redispatch.

The results demonstrate that the EC successfully delivers all evaluated flexibility requests while maintaining a positive net benefit, consistent with Theorem~\ref{th:willingness_to_activate}. The household contributions vary with the requested flexibility magnitude, reflecting the economically optimal coordination of individual flexible assets. Notably, increasing the community-level flexibility request does not necessarily increase every household's contribution. For instance, when the downward flexibility request increases from 60\% to 70\% of the submitted bid (20.70 kWh to 24.15 kWh), H1's contribution decreases slightly from approximately 5.0 kWh to 4.7 kWh, while the remaining households compensate for this reduction. {Meanwhile, full activation of upward and downward flexibility increases community net benefits to approximately 22\% and 12\% of the baseline energy cost, respectively.} These results demonstrate that the proposed redispatch mechanism can accommodate partial and full flexibility activation while maximizing the EC's economic benefit.

\section{Conclusion} \label{sec:conclusion}

This paper proposes a framework for explicit flexibility provision by ECs, encompassing flexibility envelope quantification, optimal flexibility offering, and optimal disaggregation of community-level flexibility commitments for flexibility activation. The framework guarantees the technical feasibility of the flexibility envelope and establishes a bound on flexibility prices based on the marginal cost of activating the available technical flexibility. However, a technically feasible flexibility envelope alone is insufficient to ensure economically efficient flexibility provision. By integrating optimal flexibility offering and activation, the proposed framework enables ECs to offer technically feasible flexibility while accounting for their economic interests. Numerical results demonstrate a positive correlation between the optimal flexibility quantity and the flexibility envelope, and they also highlight the influence of the flexibility window on optimal flexibility offers. Furthermore, the activation results demonstrate that ECs can fulfill the evaluated partial and full flexibility requests while achieving positive net benefits. Future research will address uncertainties in energy consumption, renewable generation, and flexibility activation, as well as their impacts on flexibility quantification and the allocation of revenues among community members.

\appendix
\label{sec:appendix}
\subsection{Proof of Theorem \ref{th:technical_flexibility}}
We first show for the downward regulation, i.e., for any $\Delta_{c,t} \in [0, \Delta_{c,t}^{\mathrm d}]$, for all $t \in \mc T^{\mathrm a}$, there exists a feasible schedule for the assets to perform the required deviation, i.e., it holds that $\tilde {\bm u}_{n} \in \mc U_n$, for all $n \in \mc P$. Let us then denote the adjusted net offtake/injection schedule by $\tilde{p}_{c,t}$, for all $t \in \mc T$ and an optimal schedule that solves Problem \eqref{eq:max_flexibility} by $\bm u_n^{\mathrm d}:=\col((u_n^{\mathrm d})_{t \in \mc T})$. For all $t\in \mc T^{\mathrm a}$, $\tilde{p}_{c,t} = p_{c,t}^\circ + \Delta_{c,t}$. 
        
From \eqref{eq:balancing_in_flexible_period}, we have that
\begin{align}
    \Delta_{c,t}^{\mathrm d}  &= \sum_{n \in \mc P}  1^\top u_{n,t}^{\mathrm d} - p_{c,t}^\circ \notag\\
  &= \sum_{n \in \mc P}  1^\top u_{n,t}^{\mathrm d} -  \sum_{n \in \mc P}  1^\top u_{n,t}^\circ \notag\\
  &= \sum_{n \in \mc P}  1^\top \left( 
  u_{n,t}^{\mathrm d} - u_{n,t}^\circ\right). \label{eq:equality1_thm1}
\end{align}
For all $t \in \mc T^{\mathrm a}$, since $\Delta_{c,t} \in [0, \Delta_{c,t}^{\mathrm d}]$, let us define 
\begin{equation}
    \Delta_{c,t} = \gamma \Delta_{c,t}^{\mathrm d},
\end{equation}
where $\gamma \in [0,1]$. Therefore, from \eqref{eq:equality1_thm1}, it holds that
\begin{align}
  \Delta_{c,t} =  \gamma \Delta_{c,t}^{\mathrm d} &= \gamma \sum_{n \in \mc P}  1^\top \left( 
  u_{n,t}^{\mathrm d} - u_{n,t}^\circ\right) \notag\\
  &= \sum_{n \in \mc P}  1^\top \gamma \left( 
  u_{n,t}^{\mathrm d} - u_{n,t}^\circ\right). 
  \label{eq:equality2_thm1}
\end{align}
 From \eqref{eq:balancing_in_flexible_period}, it must also hold, for any $\Delta_{c,t} \in [0, \Delta_{c,t}^{\mathrm d}]$ and $ t \in \mc T^{\mathrm a}$, that
 \begin{align}
     \sum_{n \in \mc P}  1^\top \tilde u_{n,t} &= \Delta_{\mathrm c,t} + \sum_{n \in \mc P}  1^\top u_{n,t}^\circ \notag\\
 &= \sum_{n \in \mc P}  1^\top \gamma \left( 
      u_{n,t}^{\mathrm d} - u_{n,t}^\circ\right) + \sum_{n \in \mc P}  1^\top u_{n,t}^\circ \notag \\
&= \sum_{n \in \mc P}  1^\top \left( 
\gamma u_{n,t}^{\mathrm d} + (1 - \gamma)  u_{n,t}^\circ
\right), \label{eq:equality3_thm1}
 \end{align}
 where the second equality is obtained by the substitution based on \eqref{eq:equality2_thm1}. The equality \eqref{eq:equality3_thm1} holds if, for all $n \in \mc P$:
 \begin{align}
     \tilde u_{n,t} = \gamma u_{n,t}^{\mathrm d} + (1 - \gamma)  u_{n,t}^\circ.
     \label{eq:equality4_thm1}
 \end{align}
 Let us now consider that \eqref{eq:equality4_thm1} also holds for $t \in \mc T \setminus \mc T^{\mathrm f}$. We need to show that $\tilde u_{n,t}$, for all $t \in \mc T\setminus \mc T^{\mathrm f}$  satisfies \eqref{eq:balancing_notin_flexible_period}.  From \eqref{eq:equality3_thm1}, we have that
 \begin{align}
     \sum_{n \in \mc P} 1^\top  \tilde u_{n,t} &=  \sum_{n \in \mc P}  1^\top \left( 
\gamma u_{n,t}^{\mathrm d} + (1 - \gamma)  u_{n,t}^\circ
\right) \notag \\
&= \gamma \sum_{n \in \mc P} 1^\top  u_{n,t}^{\mathrm d} + (1 - \gamma) \sum_{n \in \mc P}  1^\top u_{n,t}^\circ \notag \\
&= \gamma \sum_{n \in \mc P} 1^\top  u_{n,t}^\circ + (1 - \gamma) \sum_{n \in \mc P}  1^\top u_{n,t}^\circ \notag \\
&= \sum_{n \in \mc P} 1^\top  u_{n,t}^\circ \notag.
 \end{align}
 where the third equality holds 
 since $u_{n,t}^{\mathrm d}$, for all $t \in \mc T\setminus \mc T^{\mathrm f}$, satisfies \eqref{eq:balancing_notin_flexible_period}. 
 Recall that $u_{n}^{\mathrm d} \in \mc U_n$ and $u_{n}^\circ \in \mc U_n$ since they are obtained by solving optimization problems that includes the constraint \eqref{eq:flexible_individual_asset_constraint}. Thus, by constructing $\tilde{\bm u}_n$ as a convex combination of $\bm u_n^{\mathrm d}$ and $\bm u_n^\circ$, i.e.,
 \[\tilde{\bm u}_n = \gamma \bm u_n^{\mathrm d} + (1 - \gamma) \bm u_n^\circ, \]
 and by the convexity of $\mc U_n$ (Assumption \ref{as:flexible_individual_asset_constraint}), $\tilde {\bm u}_{n}$, must also be a point in $\mc U_n$, i.e., $\tilde {\bm u}_{n} \in \mc U_n$, for all $n \in \mc P$. The proof for the upward regulation follows the same arguments. \qedd 

\subsection{Proof of Theorem \ref{th:minimum_price}}

Let us denote the cost deviation function, defined based on the right-hand side of \eqref{eq:profitability_inequality}, by $J^{\mathrm d}((\Delta_{c,t}^{\mathrm r})_{t \in \mc T^{\mathrm a}})$, i.e.,
\begin{align}
        J^{\mathrm d}((\Delta_{c,t}^{\mathrm r})_{t \in \mc T^{\mathrm a}}) &= \hat J^{\mathrm{e}}((\Delta_{c,t}^{\mathrm r})_{t \in \mc T^{\mathrm a}}) - J^{\mathrm{e}}({\bm p}_c^{\circ}),
        \label{eq:cost_deviation}
\end{align}
where $ \hat J^{\mathrm{e}}((\Delta_{c,t}^{\mathrm r})_{t \in \mc T^{\mathrm a}})$ is the following parametric optimization function (parametrized by $(\Delta_{c,t}^{\mathrm r})_{t \in \mc T^{\mathrm a}}$):
\begin{equation}
	\begin{aligned}
	\hat J^{\mathrm{e}}((\Delta_{c,t}^{\mathrm r})_{t \in \mc T^{\mathrm a}}) :=  \min_{\bm u_n, \forall n \in \mc P} \ & J^{\mathrm e}(\bm p_{\mathrm c}) \\
		\mathrm{s.t.} \ & \text{\eqref{eq:flexible_individual_asset_constraint}, \eqref{eq:power_balance_community}, and \eqref{eq:balancing_flex_quantification} hold},   \\
		& \Delta_{c,t} = \Delta_{c,t}^{\mathrm r}, \forall t \in \mc T^{\mathrm a},
	\end{aligned}
	\label{eq:reschedule_1}%
\end{equation}
which defines the optimal cost of rescheduling as in Problem \eqref{eq:reschedule}. The following observation in Lemma \ref{le:cost_deviation_is_convex} is key to the proof.

\begin{lemma}
\label{le:cost_deviation_is_convex}
    The cost deviation function $J^{\mathrm d}((\Delta_{c,t}^{\mathrm r})_{t \in \mc T^{\mathrm a}})$ in \eqref{eq:cost_deviation} is convex. \eod
\end{lemma}
\begin{proof}[Proof of Lemma \ref{le:cost_deviation_is_convex}]
{The function $J^{\mathrm e}$ is convex due to Assumption \ref{as:energy_prices}. Consequently,} the function $\hat J^{\mathrm e}$ is also convex following \cite[Sect. 3.2.5]{boyd2004convex} since the parametric optimization problem is convex both in the parameters and decision variables. One can construct a convex indicator function \cite[Example 3.1]{boyd2004convex} for the convex feasible set of the optimization problem in \eqref{eq:reschedule_1} to fit the form of function discussed in \cite[Section 3.2.5]{boyd2004convex}. Thus, since $J^{\mathrm{e}}({\bm p}_c^{\circ})$ is a scalar, the statement follows.
\end{proof}

Next, focusing on the upward flexibility case, for any $\Delta_{c,t}^{\mathrm r} \in \mc D_t$, for all $t \in \mc T^{\mathrm a}$, it holds that \[\gamma =\frac{\sum_{t \in \mc T^{\mathrm a}}|\Delta_{c,t}^{\mathrm r}|}{ \sum_{t \in \mc T^{\mathrm a}}|\Delta_{c,t}^{\mathrm u}|} \in [0,1].\]     
Since $J^{\mathrm d}((\Delta_{c,t}^{\mathrm r})_{t \in \mc T^{\mathrm a}})$ is a convex function (Lemma \ref{le:cost_deviation_is_convex}), for  any $\gamma \in [0,1]$, it must hold that 
\begin{align}
     J^{\mathrm d}((\Delta_{c,t}^{\mathrm r})_{t \in \mc T^{\mathrm a}}) &\leq \gamma J^{\mathrm d}(( \Delta_{c,t}^{\mathrm u})_{t \in \mc T^{\mathrm a}}) + (1-\gamma) J^{\mathrm d}(0) \notag \\
      &= \gamma (J^{\mathrm{e,u}} - J^{\mathrm e}(\bm p_c^{\circ})) \notag \\
     &= \frac{T_s\sum_{t \in \mc T^{\mathrm a}}|\Delta_{c,t}^{\mathrm r}|}{ T_s\sum_{t \in \mc T^{\mathrm a}}|\Delta_{c,t}^{\mathrm u}|}(J^{\mathrm{e,u}} - J^{\mathrm e}(\bm p_c^{\circ})) \notag \\
     &= \lambda^{\mathrm {m,u}} T_s \sum_{t \in \mc T^{\mathrm a}}|\Delta_{c,t}^{\mathrm r}| \notag \\
     &\leq T_s\sum_{t \in \mc T^{\mathrm a}}\lambda_t^{\mathrm f}|\Delta_{c,t}^{\mathrm r}| \notag \\
     &
     = J^{\mathrm f}((\Delta_{c,t}^{\mathrm r})_{t \in \mc T^{\mathrm a}}), \notag
\end{align}
where the first equality is obtained by the definition of $J^{\mathrm d}$, i.e., $J^{\mathrm d}(0) = 0$ and $J^{\mathrm d}(( \Delta_{c,t}^{\mathrm u})_{t \in \mc T^{\mathrm a}}) = J^{\mathrm{e,u}} - J^{\mathrm e}(\bm p_c^{\circ})$; the second equality is obtained by substituting $\gamma$ and multiplying with $\tfrac{T_s}{T_s}$; the third equality is due to the definition of $\lambda^{\mathrm {m,u}}$ in \eqref{eq:price_upward}, and the last inequality is due to Definition \ref{def:bid_price_bounds}. Thus, \eqref{eq:profitability_inequality} holds for upward flexibility provision.

 For the case of downward flexibility provision, the proof follows the same lines of arguments  of that of upward provision case. \qedd 
%\end{IEEEproof}

\subsection{Proof of Theorem \ref{th:equivalence}}
\label{app:equivalence}

For a fixed flexibility direction, let
$\bm\delta:=\col((\Delta_{c,t})_{t\in\mc T^{\mathrm a}})$
and $\bm {\mc D}:=\prod_{t\in\mc T^{\mathrm a}}\mc D_t$.
For each $\bm\delta\in \bm {\mc D}$, define $\mc F(\bm\delta)$ as the set of asset
schedules $\bm u:=(\bm u_n)_{n\in\mc P}$ satisfying
\eqref{eq:flexible_individual_asset_constraint},
\eqref{eq:power_balance_community}, and
\eqref{eq:balancing_flex_quantification} with
$\Delta_{c,t}=\delta_t$ for all $t\in\mc T^{\mathrm a}$. By Theorem \ref{th:technical_flexibility}, $\mc F(\bm\delta)$ for any $\bm\delta\in\mc D$, is non-empty.
%Denote by $\mc D_{\mathrm{feas}}:=\{\bm\delta\in\mc D\mid \mc F(\bm\delta)\neq\varnothing\}$ the feasible flexibility requests. This set is nonempty because the baseline schedule is feasible for $\bm\delta=\bm 0$.

%For any $\bm\delta\in\mc D_{\mathrm{feas}}$,
For any $\bm\delta\in\mc D$,
the lower-level optimal
energy cost in \eqref{eq:bilevel_lower} is
\begin{equation}
\hat J^{\mathrm e}(\bm\delta)
=\min_{\bm u\in\mc F(\bm\delta)}
J^{\mathrm e}(\bm p_c(\bm u)).
\label{eq:appendix_optimal_rescheduling_cost}
\end{equation}
The minimum is attained because the asset constraint sets are compact
(Assumption \ref{as:flexible_individual_asset_constraint}) and the cost
function is continuous. For a fixed $\bm\delta$, both the flexibility
remuneration $J^{\mathrm f}(\bm\delta)$ and the baseline energy cost
$J^{\mathrm e}(\bm p_c^\circ)$ are constant with respect to $\bm u$.
Consequently,
\begin{align}
&\max_{\bm u\in\mc F(\bm\delta)}
\big[J^{\mathrm f}(\bm\delta)
-J^{\mathrm e}(\bm p_c(\bm u))
+J^{\mathrm e}(\bm p_c^\circ)\big] \notag\\
&\quad=J^{\mathrm f}(\bm\delta)
-\hat J^{\mathrm e}(\bm\delta)
+J^{\mathrm e}(\bm p_c^\circ).
\label{eq:appendix_fixed_request_equivalence}
\end{align}
%Maximizing both sides of \eqref{eq:appendix_fixed_request_equivalence} over $\bm\delta\in\mc D_{\mathrm{feas}}$ gives
Maximizing both sides of
\eqref{eq:appendix_fixed_request_equivalence} over
$\bm\delta\in\bm {\mc D}$ gives
\begin{align}
& \max_{\substack{\bm\delta\in\bm {\mc D},\\
\bm u\in\mc F(\bm\delta)}}
\big[J^{\mathrm f}(\bm\delta)
-J^{\mathrm e}(\bm p_c(\bm u))
+J^{\mathrm e}(\bm p_c^\circ)\big]\notag\\
&\quad=\max_{\bm\delta\in\bm {\mc D}}
\big[J^{\mathrm f}(\bm\delta)
-\hat J^{\mathrm e}(\bm\delta)
+J^{\mathrm e}(\bm p_c^\circ)\big].
\label{eq:appendix_bilevel_single_level_identity}
\end{align}
The left-hand side is exactly
\eqref{eq:single_level_optimal_quantity_calculation} while the right-hand side is the upper-level objective in
\eqref{eq:bi-level_optimal_quantity_calculation}, restricted to
lower-level-feasible requests.
Thus, both problems have the same optimal value.

Moreover, if $(\bm u^\star,\bm\delta^\star)$ solves the
single-level problem, then, $\bm u^\star$ must minimize
$J^{\mathrm e}$ over $\mc F(\bm\delta^\star)$. Otherwise, assuming that there exists a feasible schedule that has a lower $J^{\mathrm e}$ would strictly increase the objective function of the single-level problem, and, thus, would contradict the optimality of $(\bm u^\star,\bm\delta^\star)$. 
Hence, 
$\bm\delta^\star$ also solves the bilevel problem.
Conversely, any optimal flexibility request of the bilevel problem,
combined with a corresponding lower-level optimal asset schedule,
solves the single-level problem by
\eqref{eq:appendix_bilevel_single_level_identity}. 
%Therefore, the optimal flexibility quantities of the bilevel problem coincide with the projection of the single-level optimal solution set onto $\bm\delta$ \wicaksay{this sentence is not clear. what do you mean by projection of the set onto the vector $\bm\delta$?}.
%Finally, Assumption \ref{as:energy_prices} makes $J^{\mathrm e}$ convex, while $J^{\mathrm f}$ is affine and the asset and balancing constraints are convex. Hence, the equivalent single-level formulation is a convex optimization problem \wicaksay{the last two sentences seem unnecessary}.
\qedd

\subsection{Proof of Theorem \ref{th:willingness_to_activate}}
Under Assumption \ref{as:pricing_scheme_market} and considering how the bid prices are set in step 5 of Algorithm \ref{algo:bid}, $\lambda^{\mathrm f}$ satisfies Definition \ref{def:bid_price_bounds}. Thus, by Theorem \ref{th:minimum_price}, any cleared quantity does not incur losses, i.e., \eqref{eq:profitability_inequality} holds. Furthermore, by Theorem \ref{th:equivalence}, the optimal bid quantity computed from Algorithm \ref{algo:bid} is an optimal solution to Problem \eqref{eq:bi-level_optimal_quantity_calculation}. The profit function, which is the objective function of \eqref{eq:bi-level_optimal_quantity_calculation}, is concave, since $\hat J^{\mathrm e}$ is convex as shown in the proof of Lemma \ref{le:cost_deviation_is_convex}. Then it follows by the definition of a concave function that moving from any point, which in this case the origin, to a maximizer cannot decrease the function value. Therefore, since both $\Delta_{c,t}^{\mathrm{ u} \star}$ and $\Delta_{c,t}^{\mathrm{ d} \star}$ are a maximizer of their respective Problem \eqref{eq:single_level_optimal_quantity_calculation} (see step 6 of Algorithm \ref{algo:bid}), activating flexibility considering that the request is $\Delta_{c,t}^{\mathrm r} \in [\Delta_{c,t}^{\mathrm{ u} \star}, 0]$ or $\Delta_{c,t}^{\mathrm r} \in [0, \Delta_{c,t}^{\mathrm{ d} \star}]$,  for all $t \in \mc T^{\mathrm a}$, always yields the highest profit for the community, i.e., it maximizes the profit function. \qedd

\bibliography{ref}

\iffalse
\newpage

\section{Biography Section}
If you have an EPS/PDF photo (graphicx package needed), extra braces are
 needed around the contents of the optional argument to biography to prevent
 the LaTeX parser from getting confused when it sees the complicated
 $\backslash${\tt{includegraphics}} command within an optional argument. (You can create
 your own custom macro containing the $\backslash${\tt{includegraphics}} command to make things
 simpler here.)
 
\vspace{11pt}

\bf{If you include a photo:}\vspace{-33pt}
\begin{IEEEbiography}[{\includegraphics[width=1in,height=1.25in,clip,keepaspectratio]{fig1}}]{Michael Shell}
Use $\backslash${\tt{begin\{IEEEbiography\}}} and then for the 1st argument use $\backslash${\tt{includegraphics}} to declare and link the author photo.
Use the author name as the 3rd argument followed by the biography text.
\end{IEEEbiography}

\vspace{11pt}

\bf{If you will not include a photo:}\vspace{-33pt}
\begin{IEEEbiographynophoto}{John Doe}
Use $\backslash${\tt{begin\{IEEEbiographynophoto\}}} and the author name as the argument followed by the biography text.
\end{IEEEbiographynophoto}

\vfill
\fi
\end{document}